\documentclass[12pt]{article}
\usepackage[top=2.54cm,bottom=2.54cm,left=2.70cm,right=2.70cm]{geometry}
\usepackage[tbtags]{amsmath}
\usepackage{amssymb}
\usepackage{amsthm}
\usepackage{mathrsfs}
\usepackage{booktabs}
\usepackage{array}
\usepackage{setspace}
\usepackage{microtype}
\usepackage[numbers,sort&compress]{natbib}
\usepackage{graphicx}
\usepackage{float}
\usepackage[colorlinks=true,linkcolor=black,citecolor=black,urlcolor=black]{hyperref}

\allowdisplaybreaks[3]
\newtheorem{theorem}{\bf Theorem}[section]
\newtheorem{lemma}[theorem]{Lemma}
\newtheorem{proposition}[theorem]{Proposition}

\newtheorem{problem}[theorem]{Problem}

\newcommand{\out}{d^+}
\RequirePackage[normalem]{ulem} 
\RequirePackage{color}\definecolor{RED}{rgb}{1,0,0}\definecolor{BLUE}{rgb}{0,0,1} 
\definecolor{RevisionBlue}{rgb}{0.01,0.24,0.62}
\definecolor{RevisionRed}{rgb}{0.68,0.11,0.14}
\providecommand{\DIFaddtex}[1]{{\protect\color{RevisionBlue}\hypersetup{linkcolor=RevisionBlue, citecolor=RevisionBlue}\uline{#1}}} 
\providecommand{\DIFdeltex}[1]{{\protect\color{RevisionRed}\hypersetup{linkcolor=RevisionRed, citecolor=RevisionRed}\sout{#1}}} 
\providecommand{\DIFaddbegin}{} 
\providecommand{\DIFaddend}{} 
\providecommand{\DIFdelbegin}{} 
\providecommand{\DIFdelend}{} 
\providecommand{\DIFadd}[1]{\texorpdfstring{\DIFaddtex{#1}}{#1}} 
\providecommand{\DIFdel}[1]{\texorpdfstring{\DIFdeltex{#1}}{}} 
\makeatletter 
\let\sout@orig\sout 
\renewcommand{\sout}[1]{\ifmmode\text{\sout@orig{\ensuremath{#1}}}\else\sout@orig{#1}\fi} 
\makeatother 
\RequirePackage{listings} 
\RequirePackage{color} 
\lstdefinelanguage{DIFcode}{ 
  moredelim=[il][\color{red}\sout]{\%DIF\ <\ }, 
  moredelim=[il][\color{blue}\uwave]{\%DIF\ >\ } 
} 
\lstdefinestyle{DIFverbatimstyle}{ 
	language=DIFcode, 
	basicstyle=\ttfamily, 
	columns=fullflexible, 
	keepspaces=true 
} 
\lstnewenvironment{DIFverbatim}{\lstset{style=DIFverbatimstyle}}{} 
\lstnewenvironment{DIFverbatim*}{\lstset{style=DIFverbatimstyle,showspaces=true}}{} 
\begin{document}
\begin{spacing}{1.0}
\title{Counterexamples to two problems of Lichiardopol on openly disjoint cycles}
\author{Bin Chen$^a$,\; Meishuang Chen$^b$\thanks {Email address: cmsfzu07@163.com(M. Chen)},\; Siyue Liu$^b$\\
\small $^a$School of Mathematics and Statistics, Fuzhou University, Fujian, China\\
\small$^b$Center for Discrete Mathematics, Fuzhou University, Fujian, China}
\date{}
\maketitle

\noindent\textbf{Abstract.}
Lichiardopol asked the following two problems: $(1).$ Whether for every vertex of any $k$-regular tournament, there are $k$ directed cycles each of which through $v$ and every pair of them contain $v$ as unique common vertex; $(2).$ Whether for any $k$-regular tournament, there is a vertex lying on $k$ directed cycles such that every pair of them has no other common vertex. In this paper, we will answer these two problems negatively. Concretely, we first prove that the former one is true for $k\leq 4$ and disprove it for any $k\geq 5$, and then we verify that the latter one is incorrect for every $k\geq 46$.



\section{Introduction}

\noindent

All digraphs throughout this paper are finite and simple, that is, there are neither loops nor parallel arcs.  A collection of directed cycles \(C_1,C_2,\ldots,C_k\) through a common vertex \(v\) is called \emph{openly disjoint} if
\[
V(C_i)\cap V(C_j)=\{v\}
\qquad\text{for all } i,j\in \{1,2,\ldots,k\}\; \text{with}\;i\neq j.
\]
For any vertex $v\in V(D)$, let \(c_v(D)\) be the maximum size of a collection of openly disjoint cycles
through \(v\). Moreover, we denote
$c(D)$ to be the maximum $c_v(D)$ among $v\in V(D)$.

The study of openly disjoint cycles has received a great deal of attention, and there are a great number of meaningful and interesting results. For example, Thomassen in \cite{Thomassen1985a} showed that every digraph $D$ with minimum out-degree at least two satisfies that $c(D)\geq 2$. A natural problem is whether a sufficiently large minimum out-degree condition can ensure the existence of a large number of openly disjoint cycles through a common vertex. However, this is impossible in general. Actually, Thomassen \cite{Thomassen1985b} constructed a family of digraphs in which every digraph $D$ has large enough minimum out-degree and minimum in-degree but $c(D)\leq 2$. Note that the digraphs constructed by Thomassen are far from being regular.

A \emph{$k$-regular digraph} is a digraph in which every vertex has both out-degree and in-degree $k$.  In 2005, Seymour further raised the following problem in regular digraphs.

\begin{problem}[\cite{Mader2010}] \label{seymour}
Does every \(k\)-regular digraph \(D\) satisfy that $c(D)=k$?
\end{problem}

As mentioned above, we know that $c(D)=2$ for any $2$-regular digraph by a result of Thomassen \cite{Thomassen1985a}. In 2009, Mader \cite{Mader2010} further proved that this is true for 3-regular digraphs. Surprisingly, Mader disproved Problem~\ref{seymour} for any $k\geq 8$. Concretely, he 
constructed a \(k\)-regular digraph \(D\) such that $c(D)\leq k-1$. Recently, Chen, Wu and Chen further gave a negative answer to Problem~\ref{seymour} for $k=6$ and $k=7$. The remaining unsolved  cases are
$k\in\{4,5\}$. The reader are referred to \cite{Mader2010-2,Steiner2026} for more related results.

A \emph{tournament} $T$ is a digraph in which there is exactly an arc connecting every pair of its vertices, and it
is \emph{$k$-regular} if every of its vertices has both out-degree and in-degree $k$ for positive integer $k$. In 2008, Lichiardopol \cite{Lichiardopol2008} posed two problems as below.
\begin{problem}[\cite{Lichiardopol2008}] \label{Lichi}
For any  $k$-regular tournament $T$, is it true that for any vertex $v\in V(T)$, $c_{T}(v)=k$? 
\end{problem}

\begin{problem}[\cite{Lichiardopol2008}] \label{Lichi2}
For any  $k$-regular tournament $T$, is it true that $c(T)=k$? 
\end{problem}

In this paper, we will explore Problems~\ref{Lichi} and~\ref{Lichi2}, and obtain several new results. We will first show that Problem~\ref{Lichi} holds for any $k\leq 4$, and give another result for $k=5$.
\begin{theorem}\label{thm:main1}
Let $T$ be a $k$-regular tournament. For every integer $1\le k\le 4$, every vertex $v$ of $T$ satisfies  that $c_v(T)=k$. When $k=5$, every vertex $v$ of $T$ satisfies that $c_v(T)\geq 4$.
\end{theorem}

Then we disprove Problem~\ref{Lichi} for any $k\geq 5$.

\begin{theorem}\label{thm:main2}
Problem~\ref{Lichi} is not true for any $k\geq 5$.
\end{theorem}

Moreover, we verify that Problem~\ref{Lichi} is not true for any $k\geq 46$.

\begin{theorem}\label{thm:main3}
Problem~\ref{Lichi2} is not true for any $k\geq 46$.
\end{theorem}

The remainder of this paper is organized as follows. In next section, we introduce some notation. The proofs of Theorems~\ref{thm:main1} and~\ref{thm:main2}
will be provided in Section 3. Then in Section 4, we shall prove Theorem~\ref{thm:main3}.
Finally, we shall give some remarks and discussions.

\section{Preliminaries}

\noindent

For integers $\alpha$ and $\beta$, we use $[\alpha,\beta]$ to mean $\{\alpha, \alpha+1, \ldots, \beta\}$ and use $[\alpha]$ to mean $[1,\alpha]$. We only give the notation for digraphs and it is analogous for undeircted graphs. Let $D=(V,A)$ be a digraph with vertex set $V(D)$ and arc set $A(D)$. For simplicity, we sometimes use $|D|$ to mean $|V(D)|$ and use $||D||$ to mean $|A(D)|$, respectively. For any arc $(x,y)\in A(D)$, $u$ is its \emph{tail} and $v$ is its \emph{head}, and we say $x$ dominates $y$ or $y$ is dominated by $x$. Sometimes we shall write $x\rightarrow y$ for this arc $(x,y)$.

Let $x$ be a vertex of $D$. The \emph{out-neighborhood} of $x$ is the set $N^{+}_{D}(x)=\{y\in V(D):x\rightarrow y\}$, and its \emph{out-degree} is $d^{+}_{D}(x)=|N^{+}_{D}(x)|$. Similarly, the \emph{in-neighborhood} of $x$ is the set $N^{-}_{D}(x)=\{y\in V(D):y\rightarrow x\}$, and its \emph{in-degree} is $d^{-}_{D}(x)=|N^{-}_{D}(x)|$. The vertices in $N^{+}_{D}(x)$\;(resp., $N^{-}_{D}(x)$) are called the \emph{out-neighbors}\;(resp., \emph{in-neighbors}) of $x$. The \emph{maximum out-degree}\;(resp., \emph{minimum out-degree}) of $D$ is $\Delta^{+}(D)=\text{max}\{ d^{+}_{D}(x):x\in V(D)\}$\;(resp., $\delta^{+}(D)=\text{min}\{d^{+}_{D}(x):x\in V(D)\}$). Analogously, we denote by $\Delta^{-}(D)$ the \emph{maximum in-degree} and by $\delta^{-}(D)$ the \emph{minimum in-degree} of $D$, respectively.

A \emph{directed path} of length $\ell$ of $D$ is a sequence of $\ell+1$ distinct vertices $x_{1},x_{2},\ldots,x_{\ell+1}$ such that $x_{i}\rightarrow x_{i+1}$ for each $i\in [\ell]$. A \emph{directed cycle} of length $\ell$ of $D$ is a sequence of $\ell$ distinct vertices $y_{1},y_{2},\ldots,y_{\ell}$ such that $y_{i}\rightarrow y_{i+1}$ for each $i\in [\ell-1]$ and $y_{\ell}\rightarrow y_{1}$. For convenience, write $\langle y_{1},y_{2},\ldots,y_{\ell}\rangle$ for such a directed cycle. Particularly, a directed cycle of length three is also called a \emph{directed triangle}. In addition, a digraph is \emph{acyclic} if it contains no directed cycle, and a digraph is \emph{strongly connected}\;(\emph{strong} for short) if every two vertices are mutually reachable via a  directed path.

A digraph $H$ is a \emph{subdigraph} of $D$ if $V(H)\subseteq V(D)$ and $A(H)\subseteq A(D)$. For every subdigraph $H$ of $D$, we denote $ N^{+}_{H}(x)=N^{+}_{D}(x)\cap V(H)$ and $d^{+}_{H}(x)=|N^{+}_{H}(x)|$. For any $X\subseteq V(D)$, let $D[X]$ be the subdigraph induced by $X$ in $D$, and let $D-X$ be the subdigraph $D[V(D)\backslash X]$. Let us denote $N^+_{D}(X)=\{y\in V(D)\backslash:x\to y\;\text{for}\;\text{some}\;x\in X\}$ and $N^-_{D}(X)=\{y\in V(D)\backslash:y\to x\;\text{for}\;\text{some}\;x\in X\}$.
For every pair of disjoint vertex sets $Y$ and $Z$, we denote $A(Y,Z)$ to be those arcs from $Y$ to $Z$. Moreover, we say $Y$ dominates $Z$, denoted by $Y\rightarrow Z$, if every vertex in $Y$ dominates every vertex in $Z$\;(we omit the set brackets if $Y$\;(resp., $Z$) contains only one vertex); otherwise we denote $Y\nrightarrow Z$.

Next, we shall give some lemmas as below. Before presenting the following lemmas, let us introduce some other notation in undirected graphs. A \emph{matching} of an undirected graph $G$ is a set of edges such that every pair of them share no common vertex, and a \emph{perfect matching} is a matching containing all vertices. The \emph{matching number} of $G$, denoted by $\nu(G)$, is the number of edges in a maximum matching of $G$. A \emph{vertex covering} of $G$ is a set  $X\subseteq V(G)$ such that every edge of
$G$ has at least one end in $X$. The \emph{vertex covering number} of $G$, denoted by $\tau{G}$, is defined to be the number of vertices in a minimum covering. A vertex set of $V(G)$ is an \emph{independent set} if the graph induced by this set has no edge. The \emph{independence number} of $G$, denoted by $\alpha{G}$, is the number of vertices in a maximum  independent set.

Now we would like to provide several auxiliary as follows.  The first lemma, due independently to K\"{o}nig \cite{Ko31} and Egerv\'{a}ry\cite{Eg31}, asserts that in any bipartite graph the matching number is equal to its vertex covering number.
\begin{lemma}[\cite{Eg31,Ko31}]\label{max-min}
Let $G$ be a bipartite graph. Then $\nu(G)=\tau(G)$.
\end{lemma}

Then we give the relations between independence number and vertex covering number in bipartite graphs.
\begin{lemma}[\cite{Gall}]\label{inden-cover}
Let $G$ be an undirected graph. Then $\alpha(G)+\tau(G)=|G|$.
\end{lemma}

The coming lemma is the well-known Hall's Theorem.

\begin{lemma}[\cite{Hall1935}]\label{Hallinitial}
Let  $G[X,Y]$ be a bipartite graph with partite sets $X$ and $Y$. Then $G[X,Y]$ has a matching which covers every vertex in $X$ if
and only if $|N(S)|\geq |S|$ for all $S\subseteq X$.
\end{lemma}

We also need the following general version, which is called the K\"{o}nig-Ore Formula.
\begin{lemma}[\cite{Ko31,Ore55}]\label{Ko-Ore}
Let  $G=G[X,Y]$ be a bipartite graph with partite sets $X$ and $Y$. Then 
$$\nu(G)=|X|-\text{max}\{|S|-|N_G(S)|: S\subseteq X\}.$$
\end{lemma}

\section{Proof of Theorem~\ref{thm:main1}}\label{Problem1}

\noindent

In this subsection, we aim to present several auxiliary results. Let $T$ be a $k$-regular tournament. For any vertex $v\in V(T)$, we write $S_v=N_T^+(v)$ and $R_v=N_T^-(v)$.
Clearly, $|S_v|=|R_v|=k$ holds. Define the bipartite graph $G_v$ with bipartition
$(S_v,R_v)$ such that 
$ xy\in E(G_v)$ if and only if $x\to y$ in $T$ for $x\in S_v$ and $y\in R_v$. Notice that when $xy\in E(G_v)$, $\langle v,x,y \rangle$ is a directed triangle. A \emph{matching} of an undirected graph is a set of edges such that every pair of them share no common vertex, and a \emph{perfect matching} is a matching containing all vertices.

\begin{lemma}\label{lem:matching}
Let $T$ be a $k$-regular tournament. For any vertex  $v\in V(T)$, we have that
$c_v(T)=k$ if and only if $G_v$ has a perfect matching.
\end{lemma}
\noindent\textbf{Proof of Lemma~\ref{lem:matching}.}
Assume that $c_v(T)=k$. Then $T$ contains $k$ openly disjoint
directed cycles through $v$. As each directed cycle in a tournament has
length at least three, we thus get that these $k$ directed cycles use at least $2k$ distinct
vertices other than $v$. By the fact that $T$ has exactly $2k$ vertices except for $v$, we deduce that
every directed cycle must be a directed triangle. Each directed triangle is necessarily of the form
$\langle v,x_i,y_i\rangle$, where $x_i\in S_v$ and $y_i\in R_v$, and these $k$ edges $x_iy_i$ consists of a perfect matching of $G_v$.

Conversely, let $M=\{x_1y_1,x_2y_2,\ldots,x_ky_k\}$ be a perfect matching of $G_v$. For each $i\in[k]$, we know that $\langle v,x_i,y_i\rangle$ is a directed triangle $C_i$. In addition, it is easily seen that $V(C_i)\cap V(C_j)=\{v\}$ for any $i,j\in[k]$ with $i\neq j$. This proves that $c_v(T)=k$.
\hfill $\blacksquare$

\vspace{0.2cm}
The next lemma is the numerical obstruction that makes the smallest
counterexample possible.
\vspace{0.2cm}

\begin{lemma}\label{lem:hall}
Let $T$ be a $k$-regular tournament and let $v$ be a vertex of $T$. Suppose that a nonempty set $S\subseteq S_v$
satisfies $|N_{G_v}(S)|=r<|S|=s$.
Then $2r\ge s+1$ and  $2s\le k+r-1$. 
Moreover, we have $k\ge 5$, and in particular, if $k=5$, then $s=3$ and $r=2$.
\end{lemma}
\noindent\textbf{Proof of Lemma~\ref{lem:hall}.}
For simplicity, we write $S^*$ for $S_v\backslash S$, $R$ for $N_{G_v}(S)$, and $R^*$ for $R_v\backslash R$. Then $|S^*|=k-s$, $|R|=r$ and $|R^*|=k-r$. Since every vertex of $S$ dominates no
vertex of $R_v\backslash R$, and every vertex of $S_v$ has out-degree $k$
in $T$, we thus have
\[
 \sum_{x\in S}d^+_{T[S_v]}(x)\ge s(k-r).
\]
On the other hand, each arc inside $S$ is counted exactly once, so we can obtain that
\[
 \sum_{x\in S}d^+_{T[S_v]}(x)
 =\binom{s}{2}+|A_T(S,S^*)|
 \le\binom{s}{2}+s(k-s).
\]
Combining these inequalities and dividing by $s$, we infer that
$k-r\le k-(s+1)/2$, that is, $2r\ge s+1$.

Recall that $|R^*|=k-r>0$.
Observe that, for every $y\in R_v$, $N^-_{T}(y)\subseteq S_v\cup R_v$ and $d^-_{T[S_v]}(y)+d^-_{T[R_v]}(y)=k$. Together with $d^+_{T[R_v]}(y)+d^-_{T[R_v]}(y)=k-1$ and $d^+_{T[S_v]}(y)+d^+_{T[R_v]}(y)=k-1$ as $y\to v$, we can derive that $ d^-_{T[S_v]}(y)=1+d^+_{T[R_v]}(y)$.
In addition, no vertex in $S$ dominates a vertex of $R^*$. Thereby, for each
$y\in R^*$, we can deduce that
\[
 1+d^+_{T[R_v]}(y)=d^-_{T[S_v]}(y)\le |S^*|=k-s.
\]
This indicates that
\[
 \binom{k-r}{2}
 \le\sum_{y\in R^*}d^+_{T[R_v]}(y)
 \le(k-r)(k-s-1).
\]
Dividing by $k-r$ and rearranging gives $2s\le k+r-1$.

As $r<s$ and $2r\ge s+1$, we get $s\ge3$.
Combining $r\le s-1$ and $2s\le k+r-1$, one can see that
\[
 k\ge2s-r+1\ge s+2\ge5.
\]
Particularly, when $k=5$, one can get $s=3$ and $r=2$. \hfill $\blacksquare$



\vspace{0.2cm}
Now we are ready to verify Theorem~\ref{thm:main1}.

\vspace{0.2cm}
\noindent\textbf{Proof of Theorem~\ref{thm:main1}.}
Let us first consider the case that $k\in[4]$. Fix an arbitrary vertex $v$. By using Lemma~\ref{lem:hall}, we know that any nonempty set $S\subseteq S_v$
satisfies that $|N_{G_v}(S)|\geq |S|$. Hence, by Lemma~\ref{Hallinitial}, $G_v$ admits a perfect matching. From Lemma~\ref{lem:matching} we can obtain that $c_T(v)=k$, as desired.

Now we turn to the case that $k=5$. It can be derived from Lemma~\ref{lem:hall} that for any nonempty set $S\subseteq S_v$, $|S|-|N_{G_v}(S)|=1$ whenever
$|N_{G_v}(S)|<|S|$. By the Konig-Ore Formula\;(generalization of Hall's Theorem) we can obtain 
a matching of size at least $5-1=4$ in $G_v$. The corresponding four
directed triangles are openly disjoint by the matching-to-triangles construction in the proof of Lemma~\ref{lem:matching}, yielding that $c_T(v)\geq 4$. 
\hfill $\blacksquare$

\section{Proof of Theorem~\ref{thm:main2}}

\noindent

In this section, our goal is to prove Theorem~\ref{thm:main2}. Actually, we will recursively construct a family of $k$-regular tournaments to disprove Problem~\ref{Lichi} for any $k\geq 5$. Firstly, let us construct a 5-regular tournament such that there exists a vertex lie on at most 4 openly disjoint directed cycles.

\vspace{0.2cm}

\noindent\textbf{Construction of $T^5$.} Let $T^5$ be a 5-regular tournament with vertex set $V(T^5)=\{v\}\cup (U\cup U^*)\cup (W\cup W^*)$, where $U=\{u_1,u_2,u_3\}$ and $U^*=\{u^*_1,u^*_2\}$, and $W=\{w_1,w_2,w_3\}$ and $W^*=\{w^*_1,w^*_2\}$, and arc set
$A(T^5)$ consisting of $v\to U\cup U^*$, $W\cup W^*\to v$, $U\to U^*\cup W^*$, $W\to U$, $U^*\cup W^*\to W$, $u_i\to u_{i+1}$ and $w_i\to w_{i+1}$ for any $i\in[3]$, $u^*_1\to u^*_2$, $w^*_1\to w^*_2$, $u^*_1\to w^*_1$, $w^*_2\to u^*_1$, $u^*_2\to w^*_1$ and $u^*_2\to w^*_2$.

\vspace{0.2cm}

One can check that $T^5$ is a 5-regular tournament. Next, we will show that $T^5$ is a counterexample to Problem~\ref{Lichi} by showing that $c_{T^5}(v)=4$.

\begin{proposition}\label{prop:base}
$ c_v(T^5)=4.$
\end{proposition}
\noindent\textbf{Proof of Proposition~\ref{prop:base}.}
By the construction of $T^5$, we have that
\[
 N_{T^5}^+(v)=U\cup U^*\qquad     \text{and}\qquad N_{T^5}^-(v)=W\cup W^*.
\]
Note that every vertex of $U$ dominates both vertices of $W^*$, but no vertex of
$W$. Hence, we see that $N_{G_v}(U)=W^*$, that is, $|N_{G_v}(U)|=2<3=|U|$.
This follows that $G_v$ has no perfect matching.
By applying Lemma~\ref{lem:matching}, we thus get $c_v(T^5)<5$, and therefore
$c_v(T^5)\le4$.

On the other hand, it is clear that $\langle v, u_3, w^*_1 \rangle$, $\langle v, u_1, w^*_2 \rangle$,
$\langle v, u^*_1, w_1 \rangle$ and $\langle v, u^*_2, w_2 \rangle$ are four openly disjoint directed triangles passing through $v$.
This indicates that $c_v(T^5)\ge4$. In summary, we conclude that $c_v(T^5)=4$.
\hfill $\blacksquare$

\vspace{0.2cm}
Moving on, we would like to present the following important lemma, which plays a significant role in constructing counterexamples.

\begin{lemma}\label{lem:extension}
Let $k\ge5$ and let $T$ be a $k$-regular tournament with a vertex
$v$ such that the bipartite graph $G_v$ has a matching of size $k-1$.
Suppose that some set $S\subseteq N_T^+(v)$ satisfies
\[
 |S|=3\qquad \text{and} \qquad|N_{G_v}(S)|=2.
\]
Then there is a $(k+1)$-regular tournament $T'$ containing $T$
as an induced subtournament such that
\[
 c_v(T')=k
 \qquad\text{and}\qquad
 |N_{G'_v}(S)|=2,
\]
where $G'_v$ is the bipartite graph associated with $v$ in $T'$.
\end{lemma}
\noindent\textbf{Proof of Lemma~\ref{lem:extension}.}
Let $M$ be a matching of size $k-1$ in $G_v$. Since $|R_v|=k$,
there must be a vertex $r_0\in R_v$ not saturated by $M$.
The set $V(T)\backslash(S\cup\{v\})$ has size $2k-3\ge k$,
and it contains $r_0$. We may therefore choose a set $W$ of size $k$ such that
$r_0\in  W\subseteq V(T)\backslash(S\cup\{v\})$.

Now we add two new vertices $x,y$ to $T$, and orient the new arcs, for any $w\in W$ and any $w^*\in V(T)\backslash W$, by putting
\begin{equation*}\label{eq:extension}
 x\to y,\qquad
 x\to w\to y,\qquad
y\to w^*\to x.
\end{equation*}
We denote the resulting tournament by $T'$.

Each vertex of $T$ dominates exactly one of $x,y$, and is dominated by
the other, so both its out-degree and its in-degree increase from $k$
to $k+1$. The vertex $x$ dominates $y$ and the $k$ vertices of $W$,
while $y$ dominates precisely the $k+1$ vertices of
$V(T)\backslash W$. Thereby, we can get $T'$ is $(k+1)$-regular.

Note that $v\notin W$, so we have $v\to x$ and $y\to v$. It follows that
\[
 N_{T'}^+(v)=N_T^+(v)\cup\{x\},\qquad
 N_{T'}^-(v)=N_T^-(v)\cup\{y\}.
\]
Furthermore, as $S\cap W=\emptyset$, one sees that $y\to S$.
Consequently, we can deduce that
\[
 N_{G'_v}(S)=N_{G_v}(S),\qquad
 |N_{G'_v}(S)|=2<|S|=3.
\]
By combining Lemma~\ref{lem:matching} and Hall's theorem, we conclude that
$c_v(T')\le k$. 

Finally, the choice $r_0\in W$ gives $x\to r_0$.
The matching $M$ together with the new edge $xr_0$ is a matching
of size $k$ in $G'_v$.
By the matching-to-triangles construction in the proof of Lemma~\ref{lem:matching}, we are able to find $k$ openly
disjoint directed triangles through $v$ in $T'$. 
In summary, we derive that $c_v(T')=k$.
\hfill $\blacksquare$
\vspace{0.2cm}

Now we are ready to prove Theorem~\ref{thm:main2}.

\vspace{0.2cm}

\noindent\textbf{Proof of Theorem~\ref{thm:main2}.} It is sufficient to verify that for every integer $k\ge5$, there exists a $k$-regular tournament $T^k$ such that  $c_{v^k}(T_k)<k$ for some vertex $v^k\in T^k$. By Lemma~\ref{prop:base}, we know that the conclusion is true for $k=5$. By repeatedly using Lemma~\ref{lem:extension}, one can easilyily obtain a desired $k$-regular tournament $T^k$ such that there is a vertex $v^k$ satisfying that $c_{v^k}(T_k)=k-1<k$, completing the proof of Theorem~\ref{thm:main2}.
\hfill $\blacksquare$

\section{Counterexamples to Problem~\ref{Lichi2}}\label{Problem2}

\noindent

In this section, we aim to prove Theorem~\ref{thm:main3}. Specifically, we would like to construct a family of regular tournament in which every $k$-regular $T$ satisfies that $c(T)\leq k-1$. In the following, we will first give some important lemmas in Subsection~\ref{useful}, and then present the proof of Theorem~\ref{thm:main3} in Subsection~\ref{Pro2}.

\subsection{Several auxiliary results}\label{useful}

\noindent

A \emph{certificate} at a vertex $v$ in a
tournament $T$ is a pair
\[
 P_v\subseteq N_T^-(v),\qquad Q_v\subseteq N_T^+(v),\qquad P_v\to Q_v.
\]
The sets $P$ and $Q$ may be empty, and we will sometimes remove the subscript if there is no ambiguity.

The coming lemma establishes relationship between $c_T(v)$ and certificates at $v$. We will use the notation $G_v$, $S_v$ and $R_v$ as that in Section~\ref{Problem1}.

\begin{lemma}\label{hall}
Let $T$ be a tournament. For any vertex $v$ of $T$, we have
\[
    c_T(v)=|T|-1-\max_{(P,Q)}\bigl(|P|+|Q|\bigr),
\]
where the maximum is taken over all certificates at $v$.
\end{lemma}
\noindent\textbf{Proof of Lemma~\ref{hall}.}
Recall that $S_v=N_{T}^+(v)$ and $R_v=N_{T}^-(v)$, and $G_v$ is a bipartite graph with bipartition $(S_v,R_v)$ such that for any $s\in S_v$ and
$r\in R_v$, $sr\in E(G_v)$ if and only if $s\to r$ in $T$. We first show that $c_T(v)=\nu(G_v)$. Let $\mathcal{C}$ be a
family of $c_T(v)$ openly disjoint directed cycles through $v$.
For each $C\in\mathcal{C}$, write
$    C=\langle v,u_1,u_2,\ldots u_\ell \rangle$.
Since $u_1\in S_v$ and $u_\ell\in R_v$, there exists a smallest
index $i$ such that $u_i\in R_v$. Then $i\geq 2$ and
$u_{i-1}\in S_v$. As $u_{i-1}\to u_i$ in $T$, we have
$u_{i-1}u_i\in E(G_v)$. Since any two directed cycles in $\mathcal{C}$
have only $v$ in common, the edges chosen in this way form a
matching of size $c_T(v)$ in $G_v$. Hence, we get $c_T(v)\leq \nu(G_v)$.
Conversely, let $M$ be a maximum matching of $G_v$. For each
$sr\in M$, where $s\in S_v$ and $r\in R_v$, we have
$v\to s$, $s\to r$ and $r\to v$. Thus $\langle v,s,r\rangle$ is a directed
triangle in $T$. Since the edges of $M$ are pairwise
vertex-disjoint, the corresponding directed triangles are
openly disjoint through $v$. It follows that
    $c_T(v)\geq |M|=\nu(G_v)$, and therefore $c_T(v)=\nu(G_v)$.

We next show that
\[
    \alpha(G_v)=\max_{(P,Q)}\bigl(|P|+|Q|\bigr).
\]
Let $X\subseteq V(G_v)$ and put $P=X\cap R_v$ and $Q=X\cap S_v$.
By the definition of $G_v$, $X$ is an independent set of $G_v$
if and only if there is no arc from $Q$ to $P$ in $T$.
Since $T$ is a tournament, this is equivalent to $P\to Q$.
Consequently, $X$ is an independent set of $G_v$ if and only if
$(P,Q)$ is a certificate at $v$. This proves the desired equality.

Since the complement of a vertex cover is an independent set
and vice versa, we have
\[
    \tau(G_v)=|V(G_v)|-\alpha(G_v).
\]
By Lemmas~\ref{max-min},~\ref{inden-cover} as well as the fact that $|V(G_v)|=|T|-1$, we can obtain that
\[
    c_T(v)=\nu(G_v)=\tau(G_v)=|G_v|-\alpha(G_v)=|T|-1-\max_{(P,Q)}\bigl(|P|+|Q|\bigr),
\]
completing the proof of Lemma~\ref{hall}.
\hfill $\blacksquare$

\vspace{0.2cm}

Next, we would like to construct a tournament, denoted by $T(q,t)$,  which is an important part of the regular tournament in Section~\ref{Pro2}.
Before presenting $T(q,t)$, we need a auxiliary tournament $T^*$. Let $q\ge14$ and let $t$ be an integer such that
\begin{equation*}\label{t}
 \max\{1,q-14\}\le t\le q-12.
\end{equation*}

We set $\alpha=q-t-7$ and $\beta=t+4$. Clearly, $\alpha\in \{5,6,7\}$. We denote by
\[
 (\alpha_0,\alpha_1,\alpha_2)=
 \begin{cases}
 (1,2,2)&\text{if }\alpha=5,\\
 (2,2,2)&\text{if }\alpha=6,\\
 (2,2,3)&\text{if }\alpha=7.
 \end{cases}
\]

In the following, all subscripts will taken modulo the corresponding values. 

\vspace{0.2cm}

\noindent\textbf{Construction of $T^*$.} Let $T^*$ be a tournamnet satisfying that: 

$(1).$ its vertex set is $$V(T^*)=\bigcup_{W\in \{X,Y,Z\}}(W_0\cup W_1\cup W_2),$$ where $X_i,Y_i,Z_i$ have sizes $\alpha_i,\alpha_i+1,\beta$,
respectively, for each $i\in\{0,1,2\}$, and each $W_i$ has vertices $w^i_0,w^i_1,\ldots, w^i_{|W_i|-1}$;

$(2).$ its arc set, for every $i\in\{0,1,2\}$, is $w^i_j\to w^i_h$ for any $0\leq h<j\leq |W_i|-1$, $X_i\to X_{i+1}\cup Z_{i-1}\cup Z_i$, $Y_i\to X_0\cup X_1\cup X_2\cup Y_{i+1}\cup Z_{i+1}$, and $Z_i\to X_{i-1}\cup Y_{i}\cup Y_{i+1}\cup Z_{i+1}$. 

\vspace{0.2cm}
Clearly, $T^*$ is a tournanment on $2\alpha+3+3\beta=2q+1+t$ vertices. Let us first show the following.

 \begin{proposition}\label{auxi}
We have $c(T^*)\leq q-1$.
\end{proposition}
\noindent\textbf{Proof of Proposition~\ref{auxi}.}  
For each part $W_i$ with $W\in \{X,Y,Z\}$ and $i\in\{0,1,2\}$, we shrink $W_i$ into a vertex $w^*_i$ and remove the multiple arcs, and denote by $D^*$ the resulting digraph. Note that $D^*$ is also a tournament. One can see that $P_{w^*_i}=X_{i-1}\cup Y_{i+1}\cup Z_{i+1}$ and $Q_{w^*_i}=Z_{i-1}$ when $W=X$,    
$P_{w^*_i}=Z_{i}$ and $Q_{w^*_i}=X_{i-1}\cup Y_{i+1}\cup Z_{i+1}$ when $W=Y$, and $P_{w^*_i}=\emptyset$ and $Q_{w^*_i}=X_{i-1}\cup Y_i\cup Y_{i+1}\cup Z_{i+1}$ when $W=Z$. Moreover, the number of vertices outside $P_{w^*_i}\cup Q_{w^*_i}\cup \{w^*_i\}$ is $\alpha+\beta+2=q-1$ for $W=X$, and $\alpha+\beta+1=q-2$ for $W\in\{Y,Z\}$. We can thus derive for Lemma~\ref{hall} that $c_{w^*_i}(D^*)\leq q-1$. As each $T^*[W_i]$ is a transitive, we can thus deduce that $c_{w_j}(T^*)\leq q-1$ for any $j\in[0,|W_i|-1]$, implying that $c(T^*)\leq q-1$. 
\hfill $\blacksquare$

\vspace{0.2cm}

\noindent\textbf{Construction of $T(q,t)$.} Let $T(q,t)$ be a tournamnet obtained from $T^*$ by reversing several of its arcs.

$(1).$ For each $W\in \{Y,Z\}$, we reverse $w^i_{|W_i|-1}\to w^i_0$ if $|W_i|\geq 3$;

$(2).$ When $\alpha=5$, we reverse $y^1_0\to x^2_0$; When $\alpha=6$, we reverse $y^i_0\to x^i_0$, $y^i_1\to x^i_1$ and $y^i_2\to x^{i+1}_0$;
When $\alpha=7$, we reverse the arcs $y_0^i\to x_0^j$, $y_1^i\to x_0^j$ and $y_2^i\to x_1^j$ for $(i,j)=(0,0),(1,1),(1,2)$, and reverse $y^2_i\to x^2_i$ for $i\in \{0,1,2\}$ and $y^2_j\to x^0_{j-2}$ for $j\in \{2,3\}$.

\begin{proposition}\label{block}
The followings hold:

$(1).$
$c(T(q,t))\le q-1$; 

$(2).$ the out-degree of every of $T(q,t)$ is between $q$ and $q+t+1$;

$(3).$ precisely six vertices of $T(q,t)$ have out-degree
$q+t+1$.
\end{proposition}
\noindent\textbf{Proof of Proposition~\ref{block}.} We first prove $(1)$. Let us denote $D^{*}_{W_i}$ be the digraph obtained from $T(q,t)$ by shrinking $W_i$ into a vertex $w^*_i$ and deleting loops and multiple arcs in the same direction. Opposite arcs may remain.
By the construction of $T(q,t)$, take $P=P_{w^*_i}$ and $Q=Q_{w^*_i}$ to be the same sets as in Proposition~\ref{auxi}. There is no arc from $w_i^*$ to $P$, from $Q$ to $w_i^*$, or from $Q$ to $P$. Indeed, the reversed arcs between parts are all from $Y_j$ to $X_j\cup X_{j+1}$. When $W_i=X_i$, the only $Y$-part in $P$ is $Y_{i+1}$, whose arcs to $X_i$ are unchanged. When $W_i=Y_i$, the only $X$-part in $Q$ is $X_{i-1}$, whose arcs from $Y_i$ are unchanged. All arcs between distinct parts incident with $Z_i$ are unchanged. For arcs from $Q$ to $P$, when $W=X$ the set $Q$ is a $Z$-part, when $W=Y$ the set $P$ is a $Z$-part, and when $W=Z$ the set $P$ is empty.

Hence, we can deduce that the number of vertices outside $P_{w^*_i}\cup Q_{w^*_i}\cup \{w^*_i\}$ is $\alpha+\beta+2=q-1$ for $W=X$, and $\alpha+\beta+1=q-2$ for $W\in\{Y,Z\}$. Every directed cycle through $w_i^*$ meets this outside set since otherwise it would start in $Q$ after leaving $w_i^*$, end in $P$ before returning to $w_i^*$, and use an arc from $Q$ to $P$. Thereby, we get $c_{w^*_i}(D^{*}_{W_i})\leq q-1$ when $W=X$ and $c_{w^*_i}(D^{*}_{W_i})\leq q-2$ when $W\in\{Y,Z\}$.

For a family of openly disjoint directed cycles through $w_j^i$, each cycle leaving $W_i$ yields a directed cycle through $w_i^*$ in $D^{*}_{W_i}$ by taking a segment from an exit from $W_i$ to its next return to $W_i$. The resulting directed cycles are openly disjoint, since their vertices other than $w_i^*$ are vertices of the original cycles outside $W_i$. In addition, each subtournament induced by $X_i$ is transitive, and each subtournament induced by $Y_i$\;(resp., $Z_i$) is transitive if its order is two or has only one reversed arc if its order is at least three. An internal directed cycle must contain that reversed arc, so at most one internal cycle can belong to the family. Therefore, we conclude that $c_{w_j^i}(T(q,t))\leq q-1$ for any $j\in[0,|W_i|-1]$, which yields that $c(T(q,t))\leq q-1$. This proves $(1)$.

Next, we would like to verify the assertions $(2)$ and $(3)$. Concretely, we will divide the discussions into three cases, that is, $\alpha=5$, $\alpha=6$ and $\alpha=7$.  For simplicity, let us denote $X^*=X_0\cup X_1\cup X_2$, $Y^*=Y_0\cup Y_1\cup Y_2$ and $Z^*=Z_0\cup Z_1\cup Z_2$, respectively.
\vspace{0.2cm}

\noindent\textbf{Case 1. $\alpha=5$} 

\vspace{0.2cm}
Notice that $q=t+12$, so $t\geq2$. We next provide the out-degrees of all vertices of $T(q,t)$. Concretely, we will list the out-neighborhood of every vertex as below. 
\begin{itemize}
\item The out-neighborhood of $x_0^0$ is $X_1\cup Z_0\cup Z_2$, of $x_0^1$ is $X_2\cup Z_0\cup Z_1$, of $x_1^1$ is $X_2\cup Z_0\cup Z_1\cup \{x_0^1\}$, of $x_0^2$ is $X_0\cup Z_1\cup Z_2\cup \{y^1_0\}$, of $x_1^2$ is $X_0\cup Z_1\cup Z_2\cup \{x^2_0\}$.

\item The out-neighborhood of $y_0^0$ is $X^*\cup Y_1\cup Z_1$, of $y_1^0$ is $X^*\cup Y_1\cup Z_1\cup \{y_0^0\}$, of $y_0^1$ is $(X^*\backslash \{x_0^2\})\cup Y_2\cup Z_2\cup \{y_2^1\}$, of $y_i^1$ is $X^*\cup Y_2\cup Z_2\cup \{y_{i-1}^1\}$ for $i\in\{1,2\}$, of $y_i^2$ is $X^*\cup Y_0\cup Z_0\cup \{y^2_{i-1}\}$ for $i\in\{0,1,2\}$.

\item The out-neighborhood of $z_0^i$ is $X_{i-1}\cup Y_i\cup Y_{i+1}\cup Z_{i+1}\cup \{z^i_{\beta-1}\}$, of $z_j^i$ is $X_{i-1}\cup Y_i\cup Y_{i+1}\cup Z_{i+1}\cup \{z_0^i,z_1^i,\ldots,z_{j-1}^i\}$ for $j\in[\beta-2]$, of $z_{\beta-1}^i$ is $X_{i-1}\cup Y_i\cup Y_{i+1}\cup (Z_i\backslash \{z_{0}^i,z_{\beta-1}^i\})\cup Z_{i+1}$, where $i\in\{0,1,2\}$.
\end{itemize}

From above we can obtain that each vertex of $X^*$ has out-degree between $q+t-2$ and $q+t-1$,  each vertex of $Y^*$ has out-degree between $q$ and $q+1$, and each vertex of $Z^*$ has out-degree between $q$ and $q+t+1$. This proves $(2)$. Moreover, one can check that $z^0_{\beta-2},z^0_{\beta-1},z^1_{\beta-2},z^1_{\beta-1},z^2_{\beta-2},z^2_{\beta-1}$ are the only six vertices whose out-degrees are $q+t+1$, which proves $(3)$.

\vspace{0.2cm}

\noindent\textbf{Case 2. $\alpha=6$} 
\vspace{0.2cm}

It is clear that $q=t+13$. Below is a list of out-neighborhoods of all vertices. 
\begin{itemize}
\item The out-neighborhood of $x_0^i$ is $X_{i+1}\cup Z_{i-1}\cup Z_{i}\cup \{y^i_0,y^{i+2}_2\}$, of $x_1^i$ is $X_{i+1}\cup Z_{i-1}\cup Z_{i}\cup \{x^i_0,y^i_1\}$ for any $i\in\{0,1,2\}$.

\item The out-neighborhood of $y_0^i$ is $(X^*\backslash \{x^i_0\})\cup Y_{i+1}\cup Z_{i+1}\cup \{y^i_2\}$, of $y_1^i$ is $(X^*\backslash \{x^i_1\})\cup Y_{i+1}\cup Z_{i+1}\cup \{y_0^i\}$, of $y_2^i$ is $(X^*\backslash \{x^{i+1}_0\})\cup Y_{i+1}\cup Z_{i+1}\cup \{y^i_1\}$, where $i\in\{0,1,2\}$.

\item The out-neighborhood of $z_0^i$ is $X_{i-1}\cup Y_i\cup Y_{i+1}\cup Z_{i+1}\cup \{z^i_{\beta-1}\}$, of $z_j^i$ is $X_{i-1}\cup Y_i\cup Y_{i+1}\cup Z_{i+1}\cup \{z_0^i,z_1^i,\ldots,z_{j-1}^i\}$ for $j\in[\beta-2]$, of $z_{\beta-1}^i$ is $X_{i-1}\cup Y_i\cup Y_{i+1}\cup (Z_i\backslash \{z_{0}^i,z_{\beta-1}^i\})\cup Z_{i+1}$ for any $i\in\{0,1,2\}$.
\end{itemize}

Similarly, we can obtain that every vertex of $X^*$ has out-degree exactly $q+t-1$,  every vertex of $Y^*$ has out-degree exactly $q$, and every vertex of $Z^*$ has out-degree between $q$ and $q+t+1$, which proves $(2)$. In addition, we can further deduce that $z^0_{\beta-2},z^0_{\beta-1},z^1_{\beta-2},z^1_{\beta-1},z^2_{\beta-2},z^2_{\beta-1}$ are the only six vertices whose out-degrees are $q+t+1$. This proves $(3)$.

\vspace{0.2cm}

\noindent\textbf{Case 3. $\alpha=7$} 
\vspace{0.2cm}

Then $q=t+14$. We also proviide the out-neighborhoods of all vertices as follows. 
\begin{itemize}
\item The out-neighborhood of $x_0^0$ is $X_1\cup Z_0\cup Z_2\cup \{y^0_0,y^0_1,y^2_2\}$, of $x_1^0$ is $X_1\cup Z_0\cup Z_2\cup\{x^0_0,y^0_2,y^2_3\}$, of $x_0^1$ is $X_2\cup Z_0\cup Z_1\cup \{y_0^1,y_1^1\}$, of $x_1^1$ is $X_2\cup Z_0\cup Z_1\cup \{x^1_0,y^1_2\}$, of $x_0^2$ is $X_0\cup Z_1\cup Z_2\cup \{y^1_0,y^1_1,y^2_0\}$, of $x_1^2$ is $X_0\cup Z_1\cup Z_2\cup \{x^2_0,y^1_2,y^2_1\}$, of $x_2^2$ is $X_0\cup Z_1\cup Z_2\cup \{x^2_0,x^2_1,y^2_2\}$.

\item The out-neighborhood of $y_0^0$ is $(X^*\backslash \{x^0_0\})\cup Y_1\cup Z_1\cup\{y^0_2\}$, of $y_1^0$ is $(X^*\backslash \{x^0_0\})\cup Y_1\cup Z_1\cup \{y^0_0\}$, of $y_2^0$ is $(X^*\backslash \{x^0_1\})\cup Y_1\cup Z_1\cup \{y^0_1\}$, of $y_0^1$ is $(X^*\backslash \{x^1_0,x^2_0\})\cup Y_2\cup Z_2\cup\{y^1_2\}$, of $y_1^1$ is $(X^*\backslash \{x^1_0,x^2_0\})\cup Y_2\cup Z_2\cup\{y^1_0\}$, of $y_2^1$ is $(X^*\backslash \{x^1_1,x^2_1\})\cup Y_2\cup Z_2\cup\{y^1_1\}$, of $y_0^2$ is $(X^*\backslash \{x^2_0\})\cup Y_0\cup Z_0\cup\{y^2_3\}$, of $y_1^2$ is $(X^*\backslash \{x^2_1\})\cup Y_0\cup Z_0\cup\{y^2_0\}$, of $y_2^2$ is $(X^*\backslash \{x^0_0,x^2_2\})\cup Y_0\cup Z_0\cup\{y^2_0,y^2_1\}$, of $y_3^2$ is $(X^*\backslash \{x^0_1\})\cup Y_0\cup Z_0\cup\{y^2_1,y^2_2\}$.

\item The out-neighborhood of $z_0^i$ is $X_{i-1}\cup Y_i\cup Y_{i+1}\cup Z_{i+1}\cup \{z^i_{\beta-1}\}$, of $z_j^i$ is $X_{i-1}\cup Y_i\cup Y_{i+1}\cup Z_{i+1}\cup \{z_0^i,z_1^i,\ldots,z_{j-1}^i\}$ for $j\in[\beta-2]$, of $z_{\beta-1}^i$ is $X_{i-1}\cup Y_i\cup Y_{i+1}\cup (Z_i\backslash \{z_{0}^i,z_{\beta-1}^i\})\cup Z_{i+1}$, where $i\in\{0,1,2\}$.
\end{itemize}

It is not too difficult to check that every vertex of $X^*$ has out-degree exactly $q+t-1$,  every vertex of $Y^*\backslash \{y^2_3\}$ has out-degree exactly $q$ and the out-degree of $y^2_3$ is $q+1$, and every vertex of $Z^*$ has out-degree between $q$ and $q+t+1$. This proves $(2)$. Furthermore, one can see that $z^0_{\beta-2},z^0_{\beta-1},z^1_{\beta-2},z^1_{\beta-1},z^2_{\beta-2},z^2_{\beta-1}$ are the only six vertices whose out-degrees are $q+t+1$, which proves $(3)$.

\vspace{0.2cm}

By combining the previous conclusions, we thus complete the proof of Lemma~\ref{block}.
\hfill $\blacksquare$

\vspace{0.2cm}

\subsection{Proof of Theorem~\ref{thm:main3}}\label{Pro2}

\noindent

It is sufficient to construct a family of $k$-regular tournament such that every of its vertices lies on at most $k-1$ openly disjoint directed cycles, where $k\geq 46$. 

We denote
\begin{equation*}\label{params}
 q=\left\lfloor\frac{k+40}{6}\right\rfloor \qquad    \text{and}  \qquad
 t_0+t_1+t_2=k-3q-1,
\end{equation*}
where the three integers $t_i$ differ by at most one. Then $q\ge14$ and
$6q-40\le k\le6q-35$. In particular,
$3(q-14)\le k-3q-1\le3(q-12)$. When $q=14$, we also have $k-3q-1\ge3$.
Hence,  every $t_i$ satisfies that  $\max\{1,q-14\}\le t_i\le q-12$.

Let $T_i=T(q,t_i)$ be disjoint copies of the tournaments each of which has $n_i=2q+1+t_i$ vertices, where $i\in\{0,1,2\}$. Take three vertex sets $B_0,B_1$ and $B_2$ such that every of them is disjoint from $V(T_0)\cup V(T_1)\cup V(T_2)$, every pair of them contains no common vertex and each $B_i$ contains
$b_i=t_{i-1}$ vertices for any $i\in\{0,1,2\}$. It is obvious that  $$|B_0\cup B_1\cup B_2\cup V(T_0)\cup V(T_1)\cup V(T_2)|=6q+3+2\sum_{i\in\{0,1,2\}} t_i=2k+1.$$
Initially orient all arcs between the six sets by the rules
\begin{equation}\label{outer}
 V(T_i)\to V(T_{i+1})\cup B_i\cup B_{i+1}\qquad  \text{and}  \qquad
 B_i\to V(T_{i+1})\cup B_{i+1}.
\end{equation}

Then we will reverse several arcs between $B_i$ and $V(T_j)$, where $i,j\in\{0,1,2\}$. For convenience, let us denote $r(v)=\out_{T_i}(v)-q$ for each $v\in V(T_i)$ and $i\in\{0,1,2\}$. Reverse one arc from $v$
to $B_i$ if $r(v)=t_i+1$, and reverse $\min\{r(v),t_i\}$ arcs
from $v$ to $B_{i+1}$. Since $b_{i+1}=t_i$, the total number of
reversals at $v$ is $r(v)$. Therefore, the final out-degree of $v$ is
\[
 q+n_{i+1}+b_i+b_{i+1}=3q+1+t_0+t_1+t_2=k.
\]

Next, we consider the connection relationship of the vertices in each $B_i$.
Fix $i\in\{0,1,2\}$ and label the vertices of $B_i$ as
\[
    B_i=\{w^i_0,w^i_1,\ldots,w^i_{b_i-1}\},
\]
where the corresponding subscript is taken modulo $b_i$.
Let $u^i_0,u^i_1,\ldots,u^i_5$ be the six vertices of $T_i$
satisfying that $r(u^i_j)=t_i+1$ for any $j\in [0,5]$. The arc we have choossen above is
$u^i_j\to w^i_j$.

Let us label the vertices of $T_{i-1}$ as
\[
    V(T_{i-1})=\{v^{i-1}_0,v^{i-1}_1,\ldots,v^{i-1}_{n_{i-1}-1}\}.
\]
For each $ j \in [0,n_{i-1}-1]$, we put $a_j=\min\{r(v_j),t_{i-1}\}$. Denote by $s_0=6$ and
$s_j=6+\sum_{\ell=0}^{j-1}a_\ell$ for every $j\in[ n_{i-1}]$.
For each $j\in[0, n_{i-1}-1]$, reverse the arcs
\[
    v_j\to w\DIFdelbegin \DIFdel{_{i,\ell}}\DIFdelend \DIFaddbegin \DIFadd{^i_\ell}\DIFaddend ,
    \qquad \text{where}\; s_j\leq\ell<s_{j+1}.
\]
These arcs
have pairwise distinct heads for each fixed $j$ because $s_{j+1}-s_j=a_j\leq t_{i-1}=b_i$.

Observe that

$$\sum_{v\in T_{i-1}}r(v)
    =\binom{n_{i-1}}{2}-qn_{i-1}=\frac{n_{i-1}t_{i-1}}{2}.$$
Moreover, as precisely six vertices of $T_{i-1}$ satisfy that
$r(v)=t_{i-1}+1$, we thus have

$$    s_{n_{i-1}}=6+\sum_{j=0}^{n_{i-1}-1}a_j=6+\sum_{v\in T_{i-1}}r(v)-6=\frac{n_{i-1}t_{i-1}}{2}
    =\frac{n_{i-1}b_i}{2}.$$

Consequently, the heads of all the reversed arcs originally directed
towards $B_i$, counted with multiplicity, are precisely
\[
    w^i_{0},w^i_{1},\ldots,
    w^i_{\frac{n_{i-1}b_i}{2}-1}.
\]
This yields that each
vertex of $B_i$ occurs in the above sequence either
$\lfloor n_{i-1}/2\rfloor$ or
$\lceil n_{i-1}/2\rceil$ times.
Consequently, each vertex of $B_i$ gains exactly
$\lfloor n_{i-1}/2\rfloor$ or
$\lceil n_{i-1}/2\rceil$ out-neighbours.

If $b_i$ is odd, then $n_{i-1}=2q+1+b_i$ is even. We orient $B_i$ as a
regular tournament. If $b_i$ is even, then  $n_{i-1}=2q+1+b_i$ is odd. Then we orient $B_i$ as an almost
regular tournament, that is, each of its vertex has out-degree and in-degree differ by one.
In the even case, write $b_i=2m$. The sequence of heads has $\lfloor n_{i-1}/2\rfloor$ complete rounds followed by $w_0^i,\ldots,w_{m-1}^i$. Orient $w_j^i\to w_{j+d}^i$ for $1\leq d<m$, and orient each remaining antipodal pair as $w_{j+m}^i\to w_j^i$ for $0\leq j<m$. Thus $w_0^i,\ldots,w_{m-1}^i$ gain $\lceil n_{i-1}/2\rceil$ out-neighbors and have internal out-degree $m-1$, while the others gain $\lfloor n_{i-1}/2\rfloor$ out-neighbors and have internal out-degree $m$. The two sums are equal.

\DIFaddend In both cases, every vertex of $B_i$ has final out-degree
\[
 n_{i+1}+b_{i+1}+\frac{n_{i-1}+b_i-1}{2}
 =3q+1+t_0+t_1+t_2=k.
\]

Now we have completed the construction of $T$, and frome the previous results we can derive that $T$ is indeed a $k$-regular tournament. It remains to show that $c(T)\leq k-1$. Actually, we will show that $c_T(u)\leq k-1$ for any $u\in V(T)$.

For any vertex $u\in V(T_i)$, we take a maximum
certificate in $T_i$ and add $V(T_{i-1})\cup B_{i-1}$ to its incoming side, where $i\in\{0,1,2\}$.
Note taht all these vertices still dominate $V(T_i)$. By Lemma~\ref{hall}
and Proposition~\ref{block}, the resulting certificate has size at least
\[
 n_i-q+n_{i-1}+b_{i-1}=k+1.
\]
For any vertex $u\in B_i$, we take $P_u=N_T^-(u)\cap V(T_i)$ and $Q_u=V(T_{i+1})$. Clearly,
$u\to Q_u$ and $P_u\to Q_u$. Additionally, at most six arcs are reversed from $V(T_i)$
to $B_i$, so we have
\[
 |P_u|+|Q_u|\ge n_i+n_{i+1}-6
 =k+1+q-b_i-6\ge k+7,
\]
where $b_i\le q-12$. In summary,  we conclude that $c_u(T)\le k-1$ by applying Lemma~\ref{hall}.

This completes the proof of Theorem~\ref{thm:main3}.

\section{Concluding remarks}

\noindent

In this paper, we mainly study Problems~\ref{Lichi} and~\ref{Lichi2}, and answer both problems in negative. From Theorems~\ref{thm:main1} and~\ref{thm:main2} one can see that Problem~\ref{Lichi} has been completely settled. As for Problem~\ref{Lichi2}, we construct a family of $k$-regular tournaments which are the counterexamples to this problem. Let \(c_k(T)\) be the
minimum of \(c(T)\) over all \(k\)-regular tournament \(T\). By Theorem~\ref{thm:main1}, we know that Problem~\ref{Lichi2} holds for any $k\leq 4$. In other words, we have $c_k(T)=k$ for any $k\leq 4$, and $c_{k}(T)<k$ for any $k\geq 46$. In view of this, we raise the following problem.

\begin{problem}
To determine $k_0\in [5,45]$ if it exists such that $c_k(T)=k$ when $k\leq k_0$ and  $c_k(T)<k$ when $k>k_0$. 
\end{problem}

\subsection*{Declaration on the use of generative AI}

The authors used ChatGPT for mathematical discussion, assistance with developing and refining the proofs, and English language editing. The authors take full responsibility for the mathematical content, references, and final manuscript.

\subsection*{Acknowledgements}

This work was supported by the National Key R\&D Program
of China (No. 2023YFA1010202) and the National Natural Science
Foundation of China (Nos. 12471336, 12501473).

\end{spacing}
\end{document}